\documentclass{llncs}

\usepackage{amssymb}
\usepackage{amsmath}
\usepackage{color}
\usepackage{xfrac}

\newcommand{\cW}{\mathcal W}

\newcommand{\F}{{\mathbb F}}
\newcommand{\fp}{{\mathbb F}_{p}}
\newcommand{\fpn}{{\mathbb F}_{p^n}}
\newcommand{\fpk}{{\mathbb F}_{p^k}}

\newcommand{\fthreen}{{\mathbb F}_{3^n}}

\newcommand{\fthreek}{{\mathbb F}_{3^k}}
\newcommand{\Tr}{{\operatorname{Tr}}}

\begin{document}

\pagestyle{plain}

\title{Ternary vectorial cubic bent trinomials with weakly regular components in the completed MMF class$^\dagger$}

\renewcommand{\thefootnote}{$\dagger$}
\footnotetext{This work was supported by the Research Council of Norway.}

\author{Alexander Kholosha \and Mohit Pal}

\institute{The Selmer Center\\
Department of Informatics, University of Bergen\\
P.O. Box 7800, N-5020 Bergen, Norway\\
\email{oleksandr.kholosha@uib.no, mathmohit@outlook.com}}

\maketitle
\thispagestyle{plain}

\begin{abstract}
In this paper, we present an infinite class of ternary vectorial cubic bent trinomials that have only weakly regular components in the 
MMF class. We show the bentness of the component functions by considering the second-order derivatives and applying the results by Carlet 
and Kholosha on cubic-like bent functions. This class is the first to contain bent functions for infinitely many odd dimensions. 
Therefore, these functions do not belong to the completed original MMF class. 
\end{abstract}

\section{Introduction}
 \label{sec:intro}
Boolean bent functions were first introduced by Rothaus in 1976 as an interesting combinatorial object. They are functions from $\F_2^n$ to 
$\F_2$ for $n$ even, whose Hamming distance to the set of all affine functions is maximum. Equivalently, absolute square of their Walsh 
transform coefficients is constant. Later, the research in this area was stimulated by the significant relation to the topics in 
mathematics and computer science. Kumar, Scholtz and Welch in \cite{KuScWe85} generalized the notion of Boolean bent functions to the case 
of functions from $(\mathbb Z/q\mathbb Z)^n$ to $\mathbb Z/q\mathbb Z$, where $q$ is the power of a prime $p$. The complete classification 
of bent functions looks hopeless even in the binary case, and the case of $p$-ary bent functions is still more complicated. However, many 
explicit methods are known for constructing bent functions, either from scratch (with so-called primary constructions) or from other bent 
functions (in so-called secondary constructions). 

Let $\F_{p^n}$ be the finite field with $p^n$ elements, where $p$ is an odd prime and $n$ is a positive integer. Since it is a vector space 
of dimension $n$ over $\F_p$, we also use the notation $\F_p^n$ which consists of $n$-tuples of the prime field $\F_p$. Given a function 
$f$ that maps $\F_{p^n}$ to $\F_p$, the {\em Walsh transforms} of $f$ as a complex-valued function on $\F_{p^n}$ and its inverse are, 
respectively, defined by the following identities 
\[\cW_f(y)=\sum_{x\in\F_{p^n}}\zeta_p^{f(x)-\Tr_n(xy)}\quad\mbox{and}\quad\zeta_p^{f(x)}=\frac{1}{p^n}\sum_{y\in\F_{p^n}}\cW_f(y)\zeta_p^{\Tr_n(xy)},\]
where $\zeta_p = e^{\frac{2\pi i}{p}}$ is the complex primitive $p^{\rm{th}}$ root of unity, $\Tr_n$ is the absolute trace function from 
$\F_{p^n}$ to $\F_p$ given by $\Tr_n(x)=x+x^p+\cdots +x^{p^{n-1}}$. We call $\cW_f(y)$ the Walsh coefficient of $f$ at $y$. A function $f: 
\F_{p^n} \rightarrow \F_p$ is called {\em bent} if all its Walsh transform coefficients satisfy $|\cW_f(y)|^2=p^n$. According to  
\cite[Property~8]{KuScWe85}, it can be readily seen that for such a function $f$ with odd $p$ holds 
\begin{equation*}
p^{-n/2}\cW_f(y)=\left\{\begin{array}{ll}
\pm\,\zeta_p^{f^*(y)},&\ \mbox{if}\ n\ \mbox{is even or}\ n\ \mbox{is odd and}\ p\equiv 1\pmod 4\\
\pm\,i\,\zeta_p^{f^*(y)},&\ \mbox{if}\ n\ \mbox{is odd and}\ p\equiv 3\pmod 4\enspace,
\end{array}\right.
\end{equation*}
where $i$ is a complex primitive fourth root of unity. We call $f^*:\fpn\rightarrow\fp$ the {\it dual} of $f$. A function $f$ is called 
{\em weakly regular} if we can fix a complex $\nu \in \{\pm1, \pm i\}$ (called \emph{sign}) such that $p^{-n/2}\cW_f(y)=\nu 
\zeta_p^{f^*(y)}$ for every $y\in\fpn$. If $\nu=1$, we call $f$ to be {\em regular}. Bent functions which are not weakly regular are called 
{\em non weakly regular} bent functions, which are the subject of the present paper. 

Let $m \leq n$. A function $F: \F_{p^n} \rightarrow \F_{p^m}$ is called {\em vectorial} bent if the extended Walsh transform 
\[\cW_F(y,z)=\sum_{x\in\F_{p^n}}\zeta_p^{\Tr_m(zF(x))-\Tr_n(xy)}\]
has absolute value $p^{n/2}$ for all $y \in \F_{p^n}$ and $z \in \F_{p^m}^*$. Hence $F: \F_{p^n} \rightarrow \F_{p^m}$ is vectorial bent if 
and only if every component function $f_z := \Tr_m(zF)$ with $z \neq 0$, from $\F_{p^n}$ to $\F_p$ is a bent function. The set of component 
functions together with the $0$-function is then an $m$-dimensional vector space of bent functions from $\F_{p^n}$ to $\F_p$. If $m=n$, 
then a vectorial bent function $F$ is called a {\em planar} function. 

In this paper, we provide an infinite class of cubic (i.e., its algebraic degree is $3$) ternary vectorial bent functions that have only 
weakly regular components that exist both in even and odd dimensions. We show the bentness of the component functions by considering the 
second-order derivatives and applying the results by Carlet and Kholosha on cubic-like bent functions. This class is the first to contain 
bent functions for infinitely many odd dimensions. In particular, these functions do not belong to the completed original MMF class. 

\section{Vectorial Bent Trinomials}
In this section, we present our main result.

\begin{theorem}
 \label{th:trinom_wr_vec}
Let $n=3k$. Ternary vectorial function $F:\fthreen\mapsto\fthreek$ given by 
\begin{equation}
 \label{eq:trinom_wr_vec} 
F(x)=\Tr^n_k\big(x^{3^k+2}-x^{2\cdot 3^k+1}+b x^{3^j+1}\big)\enspace,
\end{equation} 
where $j\geq 0$ with
\renewcommand{\theenumi}{\roman{enumi}}
\renewcommand{\labelenumi}{(\theenumi)}
\begin{enumerate}
\item $v(k)\leq v(j)$ and any $b\in\fthreek^*$ or
\item $v(k)=v(j)+1$ and $b=1$
\end{enumerate}
is a cubic bent function ($v()$ is the $2$-adic valuation). Moreover, component functions of $F$ are all (weakly) regular bent functions in 
the completed MMF class with associated subspace $\fthreek$, and not of $\ell$-form for any $\ell$. 
\end{theorem}

\begin{proof}
Let $\eta$ be a primitive element of $\fthreek$. Since $\gcd(3^k-1,3^k+2)=1$ then $\eta^{3^k+2}$ is also a primitive element of $\fthreek$ 
and for any $\alpha\in\fthreek^*$, we can write $\alpha=\eta^{e(3^k+2)}=\eta^{3e}$ for some $e\geq 0$. Then a component functions of $F$ in 
(\ref{eq:trinom_wr_vec}) is 
\begin{align*}
\Tr_k(\alpha F(x))&=\Tr_n(\alpha x^{3^k+2}-\alpha x^{2\cdot 3^k+1}+\alpha b x^{3^j+1})\\
&=\Tr_n((\eta^e x)^{3^k+2}-\eta^{3e}x^{2\cdot 3^k+1}+\eta^{3e} b x^{3^j+1})\\
&=\Tr_n(y^{3^k+2}-y^{2\cdot 3^k+1}+\eta^{e(2-3^j)} b y^{3^j+1})\\
&=\Tr_n(y^{3^k+2}-y^{2\cdot 3^k+1}+b'y^{3^j+1})\enspace,
\end{align*}
where $y=\eta^e x$ and $b'\in\fthreek^*$. Thus, each component functions of $F$ is EA-equivalent to $\Tr_k(F(x))$ with $F$ having a 
different coefficient $b$ and it is sufficient to prove that $\Tr_k(F(x))$ is bent for every $b\in\fthreek^*$ to conclude that $F$ is 
vectorial bent. 

Further, we show that component function $f(x)=\Tr_k(F(x))$ is bent by analyzing the second-order derivatives in the direction of elements 
$c,d\in\fthreen^*$. Begin with the first-order derivative 
\begin{align*}
D_c f(x)&=\Tr_k(D_c F(x))\\
&=\Tr_k(F(c))+\Tr_n\big(bcx^{3^j}+bc^{3^j}x-(c^{2\cdot 3^k}+c^{3^k+1})x\\
&\ +(c^2+c^{3^k+1})x^{3^k}+(c^{3^k}-c)x^{3^k+1}+c^{3^k}x^2-cx^{2\cdot 3^k}\big)
\end{align*}
and then 
\begin{align*}
&D_{c,d}f(x)=\Tr_n\big((c^{3^k}d+cd^{3^k}-cd)x^{3^k}+(c^{3^k}d^{3^k}-c^{3^k}d-cd^{3^k})x\\
&\ -c^{2\cdot 3^k}d-cd^{2\cdot 3^k}+c^{3^k+1}d^{3^k}+c^{3^k}d^{3^k+1}-c^{3^k+1}d-cd^{3^k+1}+c^{3^k}d^2+c^2 d^{3^k}\\
&\ +b(c^{3^j}d+cd^{3^j})\big)\\
&=\Tr_n\big((cd^{3^{2k}}+c^{3^{2k}}d-c^{3^{2k}}d^{3^{2k}}+c^{3^k}d^{3^k}-c^{3^k}d-cd^{3^k})x\\
&\ +(c^{3^k}-c)d^{3^k+1}-(c^{3^k}-c)^{3^k}d^2+(c^{3^{2k}+1}-c^{2\cdot 3^k}-(c^{3^{2k}+1}-c^{2\cdot 3^k})^{3^k})d\\
&\ +b(c^{3^j}d+cd^{3^j})\big)\\
&=\Tr_n\big(L_c(d)x+(c^{3^k}-c)d^{3^k+1}-(c^{3^k}-c)^{3^k}d^2\\
&\ +(c^{3^k}-c)^{3^k}(c^{3^{2k}}+c^{3^k}+c)d+(bc^{3^j}+b^{3^{-j}}c^{3^{-j}})d\big)\enspace,
\end{align*}
where the linearized polynomial
\[L_c(d)=(c^{3^k}-c)^{3^{2k}}d^{3^{2k}}+(c^{3^k}-c)d^{3^k}+(c^{3^k}-c)^{3^k}d\enspace.\]
Note that $L_c(d)=0$ on $\fthreek$.

First, if $c\in\fthreek^*$ then $L_c(d)\equiv 0$ and
\[D_{c,d}f(x)=\Tr_n\big((bc^{3^j}+b^{3^{-j}}c^{3^{-j}})d\big)\enspace.\]
Since the size of the cyclotomic coset of $3$ modulo $3^n-1$ containing the exponent $1$ of $d$ equals $n$, then the latter is zero for 
every $d\in\fthreen$ if and only if $b^{3^j-1}c^{3^{2j}-1}=-1$ (since $b$ and $c$ are nonzero).  Solving the latter equation for the 
unknown $c\in\fthreen^*$ is equivalent to checking if the following modular equation has an integer solution $z$ (assume $b$ is a $t$th 
power of a primitive element of $\fthreek$) 
\[t(3^j-1)+z(3^{2j}-1)\equiv(3^k-1)/2\pmod{3^k-1}\]
and, in particular, 
\[y(3^j-1)\equiv(3^k-1)/2\pmod{3^k-1}\enspace.\]
for some $y$. Since $\gcd(3^j-1,3^k-1)=3^{\gcd(j,k)}-1$, this equivalence has a solution if and only if $(3^k-1)/(3^{\gcd(j,k)}-1)$ is even 
that is equivalent to $k/\gcd(j,k)$ is even and to $v(k)>v(j)$ but this contradicts condition (i) for $j$ and $k$. Now assume (ii) holds. 
Then $t=0$ and the equation to solve is
\[z(3^{2j}-1)\equiv(3^k-1)/2\pmod{3^k-1}\enspace.\]
Now $\gcd(3^{2j}-1,3^k-1)=3^{2\gcd(j,k)}-1$ and the equivalence has a solution if and only if $(3^k-1)/(3^{2\gcd(j,k)}-1)$ is even that is 
equivalent to $k/2\gcd(j,k)$ is even and to $v(k)>v(j)+1$ but this contradicts condition (ii) for $j$ and $k$. Therefore, for every 
$c\in\fthreek^*$ there exists $d\in\fthreen^*$ such that $D_{c,d}f$ is a nonzero constant function. Further assume $c\notin\fthreek$. 

Further, if $\Tr^n_k(c)\neq 0$ (then $c\notin\fthreek$) and also take $d\in\fthreek^*$ that gives 
\[D_{c,d}f(x)=\Tr_n\big((bc^{3^j}+b^{3^{-j}}c^{3^{-j}})d\big)=\Tr_k\big((b\Tr^n_k(c)^{3^j}+b^{3^{-j}}\Tr^n_k(c)^{3^{-j}})d\big)\enspace.\]
Since the size of the cyclotomic coset of $3$ modulo $3^k-1$ containing the exponent $1$ of $d$ equals $k$, then the latter is zero for 
every $d\in\fthreek$ if and only if
\[b^{3^j-1}\Tr^n_k(c)^{3^{2j}-1}=-1\enspace.\]
This is sufficient to show that $b^{3^j-1}x^{3^{2j}-1}=-1$ does not hold for any $x\in\fpk$ and this was proven just above. Therefore, for 
every such $c$, there exists $d\in\fthreek^*$ such that $D_{c,d}f$ is a nonzero constant function. 

Finally, take $c\in\fthreen$ with $\Tr^n_k(c)=0$ and this holds if and only if $c=l-l^{3^k}$ for some $l\in\fthreen$. Since 
$c\notin\fthreek$ or, equivalently, $\Tr^n_k(l)\neq 0$ then 
\[L_c(d)=-(l^{3^{2k}}+l^{3^k}+l)(d^{3^{2k}}+d^{3^k}+d)=-\Tr^n_k(l)\Tr^n_k(d)\]
and, in addition to $\fthreek$, other root of $L_c(d)$ is $c$. This means that for such $c$, we know $3^{2k}$ roots of $L_c(d)$ belonging 
to the $2$-dimensional $\fthreek$-linear vector space expanded by the basis $\{1,c\}$. Further, take $d=cs$ with $s\in\fthreek^*$ to obtain 
\begin{align*}
&D_{c,d}f(x)=\Tr_n\big((c^{3^k}-c)c^{3^k+1}s^2-(c^{3^k}-c)^{3^k}c^2 s^2+(bc^{3^j}+b^{3^{-j}}c^{3^{-j}})cs\big)\\
&=\Tr_k\big(s^2\Tr^n_k(c^{2\cdot 3^k+1}-c^{3^{2k}+2})+s\Tr^n_k(bc^{3^j+1}+b^{3^{-j}}c^{3^{-j}+1})\big)\\
&=\Tr_k\big(s\Tr^n_k(bc^{3^j+1}+b^{3^{-j}}c^{3^{-j}+1})\big)\enspace.
\end{align*}
Since the size of the cyclotomic coset of $3$ modulo $3^k-1$ containing the exponent $1$ of $s$ equals $k$, then $D_{c,d}f(x)$ is zero for 
every $s\in\fthreek$ if and only if $\Tr^n_k\big(bc^{3^j+1}+b^{3^{-j}}c^{3^{-j}+1}\big)=0$ or, equivalently,
\[\Tr^n_k\big(b^{3^j}c^{3^j(3^j+1)}+bc^{3^j+1}\big)=b^{3^j}\Tr^n_k\big(c^{3^j+1}\big)^{3^j}+b\Tr^n_k\big(c^{3^j+1}\big)=0\enspace.\]
This holds if and only if $\Tr^n_k\big(c^{3^j+1}\big)=0$ or $b^{3^j-1}\Tr^n_k\big(c^{3^j+1}\big)^{3^j-1}=-1$. 

Note that 
\begin{align*}
\Tr^n_k\big(c^{3^j+1}\big)&=\Tr^n_k\big((l-l^{3^k})^{3^j+1}\big)\\
&=\Tr^n_k\big(l^{3^j+1}-l^{3^k+3^j}-l^{3^{k+j}+1}+l^{3^k(3^j+1)}\big)\\
&=-\Tr^n_k\big(l^{3^{k+j}+1}+l^{3^k+3^j}+l^{3^j+1}\big)\\
&=-\Tr^n_k\big((l^{3^{2k}}+l^{3^k}+l)l^{3^j}\big)\\
&=-\Tr^n_k(l)^{3^j+1}\neq 0
\end{align*}
and then $b^{3^j-1}\Tr^n_k\big(c^{3^j+1}\big)^{3^j-1}=b^{3^j-1}\Tr^n_k(l)^{3^{2j}-1}$. It was shown earlier in the proof that 
$b^{3^j-1}x^{3^{2j}-1}=-1$ does not hold for any $x\in\fpk$. 

Combining all particular cases, conclude that for every $c\in\fthreen^*$ there exists $d\in\fthreen^*$ such that $D_{c,d}f(x)$ is a nonzero 
constant defined by $c$ and $d$ that does not depend on $x$. Thus, $f$ is cubic-like bent and it remains to apply \cite[Theorem~4]{CaKh25} 
to conclude that $f$ is bent and $F$ is a cubic vectorial bent function.\qed 
\end{proof}

It is easy to show that component functions of \eqref{eq:trinom_wr_vec} are in the completed MMF class since they are affine on every coset 
of $\fthreek$ (see \cite[Proposition~2]{CaKh25}). Checking that all of them are weakly regular can be done by going to the three-variate 
representation and calculating the Walsh transform.

%\bibliographystyle{splncs04}
%\bibliography{IEEEabrv,mrabbrev,all}

\end{document}